\documentclass[12pt,a4paper]{article}
\usepackage[T1]{fontenc}
\usepackage{lmodern}
\usepackage[a4paper,left=27mm,right=27mm,top=27mm,bottom=27mm,
 headheight=16pt,headsep=13pt,footskip=32pt]{geometry}
\usepackage{amsmath,amssymb,mathtools,amsthm,microtype}
\usepackage{tikz}
\usetikzlibrary{arrows.meta}
\usepackage{fancyhdr}
\usepackage[unicode,colorlinks,hypertexnames=false]{hyperref}
\usepackage{bookmark}
\definecolor{ink}{HTML}{000000}
\definecolor{ocean}{HTML}{115C70}
\definecolor{muted}{HTML}{46606F}
\definecolor{pale}{HTML}{AECCD1}
\definecolor{wash}{HTML}{EAF4F4}
\definecolor{rust}{HTML}{9C481E}
\hypersetup{linkcolor=ocean,citecolor=ocean,urlcolor=ocean,
 pdftitle={The Bellman function of the Beurling--Ahlfors transform},
 pdfauthor={Komla Domelevo and Stefanie Petermichl},
 pdfsubject={The shifted sharp inequality and the quasiconcave envelope},
 pdfkeywords={Beurling transform, Bellman function, quasiconcavity, Burkholder function},
 pdfdisplaydoctitle=true,bookmarksopen=true,bookmarksdepth=2}
\newcommand{\running}[1]{\markboth{#1}{#1}}
\newcommand{\folio}{\sffamily\small\bfseries\color{ocean}\thepage}
\fancypagestyle{first}{\fancyhead{}}
\makeatletter
\renewcommand{\section}{\@startsection{section}{1}{0pt}
 {-2.6ex plus -1ex minus -.2ex}{1.25ex plus .2ex}
 {\normalfont\Large\bfseries\color{ink}}}
\renewcommand{\subsection}{\@startsection{subsection}{2}{0pt}
 {-2ex plus -.7ex minus -.1ex}{.85ex plus .2ex}
 {\normalfont\large\bfseries\color{ocean}}}
\makeatother
\newtheoremstyle{paper}{7pt}{7pt}{\itshape}{}{\bfseries\color{ocean}}{.}{.45em}{}
\theoremstyle{paper}
\newtheorem{theorem}{Theorem}

\newtheorem{lemma}[theorem]{Lemma}

\newcommand{\lead}[1]{\par\addvspace{5pt}\noindent{\bfseries\color{ocean}#1.}\enspace}
\newcommand{\R}{\mathbb R}
\newcommand{\C}{\mathbb C}
\newcommand{\T}{\mathbb T}

\newcommand{\Z}{\mathbb Z}
\newcommand{\A}{\mathcal A}

\newcommand{\av}[1]{\bigl\langle #1\bigr\rangle}

\newcommand{\sect}[1]{\S\hspace{.05em}\ref{#1}}

\definecolor{warm}{HTML}{FAEFE5}
\newcommand{\pp}{p^{\ast}}
\newcommand{\dd}{\mathop{}\!\mathrm{d}}
\newcommand{\ind}{\mathbf{1}}
\newcommand{\pa}{\partial}
\newcommand{\pb}{\bar\partial}

\newcommand{\rd}{\mathrm{rc}}
\newcommand{\qc}{\mathrm{qc}}
\newcommand{\SH}[1]{\running{#1}}
\begin{document}
\color{ink}\pagecolor{white}
\setlength{\abovedisplayskip}{10pt plus 2pt minus 2pt}
\setlength{\belowdisplayskip}{10pt plus 2pt minus 2pt}
\setlength{\abovedisplayshortskip}{5pt}
\setlength{\belowdisplayshortskip}{7pt}
\thispagestyle{first}
\begin{center}
{\fontsize{23}{28}\selectfont\bfseries The Bellman function of the\\[2pt]
Beurling--Ahlfors transform\par}
\vspace{10pt}
{\large Komla Domelevo and Stefanie Petermichl\par}
\end{center}
\vspace{-5pt}
\begin{quotation}\small
\noindent\textbf{Abstract.}
We determine the sharp integral inequality obtained by adding
independent complex constants to a function and its
Beurling--Ahlfors transform on the torus.
Remarkably, for every \(1<p<\infty\), the resulting Bellman
function coincides with the one obtained by Burkholder for
differentially subordinate martingales with the same initial
values.
The main step is to show, using a recent theorem of Agazzi
and collaborators, that the least rank-one concave majorant
of the Beurling integrand is quasiconcave.
\end{quotation}

\section{The question}\label{question}
\running{The shifted inequality}
Write \(\av{\cdot}\) for the normalized average on
\(\T^2=(\R/2\pi\Z)^2\). We identify \(m=(m_1,m_2)\in\Z^2\) with
\(m_1+i m_2\). The Beurling--Ahlfors transform \(S\) has multiplier
\(\bar m/m\) for \(m\ne0\) and vanishes on constants. Let \(\A\) denote
the complex-valued trigonometric polynomials of mean zero.

Fix \(1<p<\infty\), put \(\pp=\max\{p,p/(p-1)\}\) and write
\(K=\pp-1\). On the torus the result of Agazzi and collaborators
\cite[Corollary~2]{Ag} gives \(\av{|Sf|^p}\leq K^p\av{|f|^p}\)
for \(f\in\A\). What is the best bound if we add a constant to
each of the two entries? Put
\begin{equation}\label{Bdef}
\begin{aligned}
 P(a,b)&=|b|^p-K^p|a|^p,\\
 B(a,b)&=\sup_{f\in\A}\av{P(a+f,b+Sf)},\qquad a,b\in\C .
\end{aligned}
\end{equation}
We shall refer to \(P\) as the Beurling integrand,
following the terminology of \cite{AIPS}.
The constants \(a\) and \(b\) are independent. In particular, \(S\)
acts only on \(f\). The zero function gives \(B\ge P\).

Let \(U\) be Burkholder's function \cite{Bu},
\[
 U(a,b)=p\left(1-\frac1{\pp}\right)^{p-1}
          (|b|-K|a|)(|a|+|b|)^{p-1}.
\]
\begin{theorem}\label{main}
For every \(a,b\in\C\) the value of \(B\) is given by
\[
\begin{array}{c|cc}
     & |b|\le K|a| & |b|\ge K|a|\\ \hline
 p>2 & P(a,b)& U(a,b)\\
 1<p<2 & U(a,b)&P(a,b).
\end{array}
\]
For \(p=2\), \(B=P=U\).
\end{theorem}

Remarkably, the function in Theorem~\ref{main} coincides
with the Bellman function obtained by Burkholder
\cite[Remark~1.2]{Bu} for differentially subordinate
martingales with prescribed initial values.

\SH{The two regions}
\section{Where does the zero function suffice?}\label{regions}
The two formulas agree on the line \(|b|=K|a|\), where both vanish.
Consider \(p=4\) and \(p=4/3\). In both cases \(K=3\), so the dividing
line is the same. The regions in which the zero function is optimal
exchange places.

\begin{center}
\begin{tikzpicture}[x=1cm,y=1cm,>=Stealth,font=\small]
\foreach \offset/\lab/\uppertext/\lowertext/\upfill/\lowfill in
  {0/{4}/U/P/warm/wash,7.1/{4/3}/P/U/wash/warm}{
 \begin{scope}[xshift=\offset cm]
 \fill[\upfill] (0,0)--(0,2.95)--(4.5,2.95)--cycle;
 \fill[\lowfill] (0,0)--(4.5,0)--(4.5,2.95)--cycle;
 \draw[ocean!80!black,line width=.9pt] (0,0)--(4.5,2.95);
 \draw[->,muted] (0,0)--(4.98,0) node[below,black] {\(3|a|\)};
 \draw[->,muted] (0,0)--(0,3.35) node[left,black] {\(|b|\)};
 \node at (2.18,3.45) {\bfseries \(p=\lab\)};
 \node at (1.14,2.18) {\(B=\uppertext\)};
 \node at (3.3,.77) {\(B=\lowertext\)};
 \end{scope}}
\end{tikzpicture}
\end{center}
For instance, take \(p=4\) and \((a,b)=(0,1)\). The choice \(f=0\)
gives \(1\), whereas the theorem gives
\[
 \sup_{f\in\A}\left\{\av{|1+Sf|^4}-81\av{|f|^4}\right\}
    =4\left(\frac34\right)^3=\frac{27}{16}.
\]
At \((a,b)=(1,0)\), the supremum is \(-81\), already attained at \(f=0\).

\subsection{Two inequalities}
Denote the function in the table by \(E\). Astala, Iwaniec, Prause
and Saksman \cite[Theorem~4.2]{AIPS} identified \(E\) as the least
rank-one concave majorant of \(P\). We explain this terminology
in \sect{force}. Our question is whether \(E\) controls all periodic
perturbations of the pair.

To show that \(B\le E\) we shall prove that \(E\) itself satisfies
\begin{equation}\label{EE}
 \av{E(a+f,b+Sf)}\le E(a,b)\qquad(f\in\A).
\end{equation}
We call a majorant of \(P\) a \emph{supersolution} if
it satisfies \eqref{EE} in place of \(E\).
Every supersolution bounds \(B\) from above, as is
immediate from its definition \eqref{Bdef}.

Burkholder's function \(U\) is a supersolution by
\cite[Corollary~2]{Ag}. We shall show that \(E\)
is the \emph{least} supersolution and that
\[
             P\le B=E\le U.
\]
Thus the exact solution agrees with the obstacle \(P\)
on one region and with the supersolution \(U\) on the other.

The subtlety in proving \eqref{EE} is that even when the
starting pair lies in one region, the perturbed pair may
visit both.


For the converse we use the operator in \eqref{Bdef}. On a single
frequency line \(S\) is multiplication by a fixed complex number of
modulus one. High-frequency oscillations let us follow this first
perturbation by a second one which depends on the outcome of the first.
This forces a concavity property of \(B\) and gives \(B\ge E\).

\lead{Passing to \(L^p\)}
The theorem at \(a=b=0\) gives the norm bound for \(S\).
By density we may then take the supremum in \eqref{Bdef} over
all mean-zero functions in \(L^p(\T^2)\).

\lead{The case \(p=2\)}
At \(p=2\) the mixed terms average to zero, and
\(\av{|Sf|^2}=\av{|f|^2}\) by Plancherel. This proves the assertion
at \(p=2\). We assume \(p\ne2\) from now on.

\SH{Gradients and Fourier multipliers}
\section{The result we use about gradients}\label{gradient}

\subsection{Which entry is which?}
To a pair \(a,b\in\C\) associate the real-linear map
\[
 A\zeta=b\zeta+a\bar\zeta,\qquad \zeta\in\C .
\]
This describes every real \(2\times2\) matrix. Its determinant is
\(|b|^2-|a|^2\), and its operator norm is \(|b|+|a|\).
To understand the order of the coefficients, let \(\varphi\) be a smooth
complex-valued periodic function. Write
\[
 \pa=\tfrac12(\pa_1-i\pa_2),\qquad
 \pb=\tfrac12(\pa_1+i\pa_2).
\]
Its real differential acts by
\(D\varphi\,\zeta=(\pa\varphi)\zeta+(\pb\varphi)\bar\zeta\).
On \(e^{i m\cdot\xi}\) the multipliers of \(\pa\) and \(\pb\) are
\(i\bar m/2\) and \(im/2\), respectively. Thus
\[
       f=\pb\varphi\qquad\Longrightarrow\qquad Sf=\pa\varphi .
\]
Conversely, given \(f\in\A\), take
\(\widehat\varphi(m)=2\widehat f(m)/(im)\) for \(m\ne0\) and
\(\widehat\varphi(0)=0\). Adding \(D\varphi\) to \(A\) is therefore
exactly the perturbation
\[
                  (a,b)\longmapsto(a+f,b+Sf).
\]

A continuous function \(H\) of the matrix is called \emph{quasiconvex}
if \(H(A)\le\av{H(A+D\varphi)}\) for all \(A\) and all such \(\varphi\).
For quasiconcavity the inequality is reversed. Smooth periodic functions
can be approximated together with their first derivatives by trigonometric
polynomials. Hence \eqref{EE} says precisely that \(E\) is quasiconcave.
By proving this inequality we shall give an affirmative
answer to the question of Ba\~nuelos
\cite[Question~8.4.4]{Ba} concerning \(\widetilde U^\#\).

\subsection{The theorem of Agazzi and collaborators}
The input to our proof is Theorem~1 of \cite{Ag}. We do not assume
the norm estimate. In our notation their theorem states that
\begin{equation}\label{Lbase}
 L(A)=
 \begin{cases}
 |b|^2-|a|^2,& |a|+|b|\le1,\\
 2|b|-1,& |a|+|b|>1 .
 \end{cases}
\end{equation}
is quasiconvex. In the language of the operator, writing
\(\ell(a,b)=L(A)\), this means that
\[
        \ell(a,b)\le\av{\ell(a+f,b+Sf)} \qquad (f\in\A).
\]
The determinant has unchanged average under our perturbations.
Indeed, this is exactly the Plancherel calculation on the preceding page.
We may therefore add or subtract any multiple of the determinant
without affecting quasiconvexity. We may also exchange \(|a|\) and
\(|b|\) in \eqref{Lbase} by conjugating the \emph{values} of both \(A\)
and \(\varphi\). Indeed, \(\overline{A\zeta}=\bar a\zeta+\bar b\bar\zeta\).

\SH{The scale integral}
\section{One notation for both ranges of \texorpdfstring{\(p\)}{p}}\label{scale}
Put \(k=p-1\). In the range \(p<2\) we have \(K=1/k\). We exchange
the two coordinates in that range and set
\[
 (x,y)=
 \begin{cases}
 (|a|,|b|),& p>2,\\
 (|b|,|a|),& 1<p<2 .
 \end{cases}
 \qquad r=\frac{x+y}{p},\qquad v=\frac{y}{k}.
\]
Thus \(y\le kx\) describes the region where we want \(B=P\) in
\emph{both} cases. Notice that \(r=(x+kv)/(1+k)\) lies between
\(x\) and \(v\).

\subsection{The function to be proved quasiconvex}
It is convenient to change the sign and normalize the coefficients.
Write \(G=-c_p E\), where
\[
 c_p=
 \begin{cases}
 2/\big(p(p-2)k^p\big),&p>2,\\
 2/\big(p(2-p)\big),&1<p<2 .
 \end{cases}
\]
In the formula for \(U\), the sum of the moduli is \(pr\). The
factor \(|b|-K|a|\) is \(-k(x-v)\) for \(p>2\) and \(x-v\) for
\(p<2\). Substituting in Theorem~\ref{main} gives
\begin{equation}\label{Ggoal}
 G(x,y)=
 \begin{cases}
 \displaystyle\frac{2}{p(p-2)}(x^p-v^p), & y\le kx,\\[6pt]
 \displaystyle\frac{2}{p-2}(x-v)r^{p-1}, & y\ge kx .
 \end{cases}
\end{equation}
Here and below quasiconvexity of a function written in \(x,y\)
refers to its dependence on the matrix \(A\). Since \(c_p>0\), it
suffices to prove that \(G\) is quasiconvex.

\subsection{Introducing a cutoff}
Use \eqref{Lbase} with \(|b|,|a|\) in the order \(y,x\), at scale
\(pt\). More explicitly, evaluate at \(A/(pt)\), with conjugation
if needed, multiply by \((pt)^2\) and subtract \(y^2-x^2\).
The result is the quasiconvex function
\[
 D_t(x,y)=\ind_{\{x+y>pt\}}\big[x^2-(y-pt)^2\big].
\]
The scale integrals of Baernstein and Montgomery-Smith
\cite[(1.2a)--(1.2b)]{BM} lead to Burkholder's function.
We leave the lower limit \(s>0\) free and put
\begin{equation}\label{Q}
 Q_s(x,y)=\frac{s^{p-2}}{p-2}(x^2-y^2)
       +\int_s^\infty D_t(x,y)t^{p-3}\dd t .
\end{equation}
Each \(Q_s\) is quasiconvex. The first term is a multiple of the
determinant, and the integral has positive weights. On bounded sets
of matrices \(D_t\) vanishes uniformly for large \(t\), so we may
interchange the integral and the periodic average.

\SH{Finding the correction}
\section{How to choose the correction}\label{correction}
The integral in \eqref{Q} stops at \(r=(x+y)/p\). We want its
presence or absence to distinguish the two regions in \eqref{Ggoal}.
This suggests trying \(s=x\), since
\[
             r\le x\quad\Longleftrightarrow\quad y\le kx .
\]
There is a catch. Quasiconvexity has been proved for each
\emph{fixed} \(s\). We cannot simply make \(s\) depend on the matrix.
We shall add a function of \(y\) to \(Q_s\) and then take the
supremum over all constant cutoffs.

\subsection{What is missing on the line \texorpdfstring{\(x=s\)}{x = s}?}
For fixed \(s>0\) the correction we need on this line is
\(h_s(y)=G(s,y)-Q_s(s,y)\). We compute it on the two sides of \(ks\).

\lead{When \(y\le ks\)}
The integral is zero at \(x=s\). Subtracting the quadratic term of
\eqref{Q} from the first line of \eqref{Ggoal} gives
\begin{equation}\label{smallh}
 h_s(y)=\frac{s^{p-2}y^2}{p-2}-\frac{s^p}{p}
             -\frac{2v^p}{p(p-2)},\qquad v=\frac yk .
\end{equation}

\lead{When \(y\ge ks\)}
For any \(x\) with \(r\ge s\), expanding \(x^2-(y-pt)^2\) and
integrating the three powers of \(t\) in \eqref{Q} gives
\begin{align}
 Q_s(x,y)
 &=\frac{x^2-y^2}{p-2}r^{p-2}
       +2pv(r^{p-1}-s^{p-1})-p(r^p-s^p) \notag\\
 &=\frac{2}{p-2}(x-v)r^{p-1}-2pvs^{p-1}+ps^p .
 \label{integrated}
\end{align}
In the last line we used \(x+y=pr\) and \(y=kv\).
At \(x=s\) the first term is exactly the second line of
\eqref{Ggoal}. Thus the remaining correction is linear in \(y\),
\begin{equation}\label{largeh}
               h_s(y)=2pvs^{p-1}-ps^p .
\end{equation}

\subsection{Why this correction is allowed}
The two formulas give the same value \(ps^p\) and the same slope
\(2ps^{p-1}/k\) at \(y=ks\). For \(0<y<ks\),
\[
 h_s''(y)=\frac{2s^{p-2}}{p-2}
       \left[1-\frac1k\left(\frac{y}{ks}\right)^{p-2}\right]\ge0 .
\]
For \(p<2\) both the denominator and the bracket are negative.
Since \(h_s'(0)=0\), \(h_s\) is convex and nondecreasing. As \(y\)
is the modulus of a linear coordinate of \(A\), \(h_s(y)\) is convex
in \(A\). Thus \(W_s=Q_s+h_s\) is quasiconvex.

\SH{Optimizing the cutoff}
\section{Which cutoff gives the largest value?}\label{optimization}
We have \(W_x(x,y)=G(x,y)\) for \(x>0\) by construction. We claim that
\begin{equation}\label{sup}
                  G(x,y)=\sup_{s>0} W_s(x,y).
\end{equation}
The inequality to check is \(W_s(x,y)\le G(x,y)\) for every \(s\).

\subsection{Differentiation in \texorpdfstring{\(s\)}{s}}
Fix \(x,y\), and put \(d=ps-y\). Differentiate \eqref{Q} at the
lower limit. Since \(x+y>ps\) means \(x>d\), we obtain
\begin{align*}
 s^{3-p}\pa_s Q_s
 &=x^2-y^2-\ind_{\{x>d\}}(x^2-d^2)\\
 &=\big(\min\{x,d\}\big)^2-y^2 .
\end{align*}
For the correction, differentiating \eqref{smallh} and \eqref{largeh}
at fixed \(y\) gives
\[
 s^{3-p}\pa_s h_s(y)=
 \begin{cases}
 y^2-s^2,& y\le ks,\\
 2psy-p^2s^2=y^2-d^2,& y\ge ks .
 \end{cases}
\]
Here \(y\le ks\) means \(s\le d\). The right side is therefore
\(y^2-(\min\{s,d\})^2\). The two one-sided derivatives agree at each
change of formula.

\subsection{The cancellation}
Adding the last two identities cancels \(y^2\). If \(d<0\), both
minima equal \(d\), so their squares cancel as well. With
\(d_+=\max\{d,0\}\) we may write
\begin{equation}\label{cutder}
 \boxed{\displaystyle
 s^{3-p}\pa_s W_s(x,y)=
       \big(\min\{x,d_+\}\big)^2-\big(\min\{s,d_+\}\big)^2 .}
\end{equation}
The same nonnegative upper bound is imposed on \(x\) and \(s\)
before squaring. Thus \(W_s\) is nondecreasing for \(s<x\) and
nonincreasing for \(s>x\). This proves \eqref{sup} when \(x>0\).

\par\smallskip\begingroup\centering
\begin{tikzpicture}[x=3.45cm,y=3.30cm,>=Stealth,font=\small]
\foreach \shiftx/\yy in {0/0,7.1/4}{
 \begin{scope}[xshift=\shiftx cm]
 \draw[muted,->] (0,-.418)--(0,.067);
 \draw[muted,->] (0,0)--(1.63,0) node[right] {\(s\)};
 \node[left,muted] at (0,0) {\(0\)};
 \node[ocean] at (.70,.146) {\(W_s(1,\yy)-G(1,\yy)\)};
 \draw[densely dashed,muted] (1,0)--(1,-.38);
 \node[below] at (1,-.35) {\(1\)};
 \end{scope}}
\draw[ocean,line width=1.15pt] plot[domain=0:.25,samples=14]
 (\x,{-15/64+3.75*(\x)^4}) -- plot[domain=.25:1.50,samples=60]
 (\x,{-.25*((\x)^2-1)^2});
\fill[ocean] (1,0) circle[radius=1.65pt];
\begin{scope}[xshift=7.1cm]
\draw[rust,line width=1.15pt] (0,0)--(1.25,0)
 -- plot[domain=1.25:1.33333,samples=16]
 (\x,{-5*(\x-1.25)^2-(28/3)*(\x-1.25)^3-4*(\x-1.25)^4})
 -- plot[domain=1.33333:1.50,samples=22]
 (\x,{.25-64/81+125/192-.25*((\x)^2-1)^2});
\fill[rust] (1,0) circle[radius=1.65pt];
\end{scope}
\end{tikzpicture}\par
{\small At \(p=4\) the maximum on the left occurs only at \(s=1\).
On the right all \(0<s\le5/4\) work.\par}
\endgroup\smallskip

If \(x=0<y\), every \(0<s<y/p\) gives \(W_s=G\) by
\eqref{integrated} and \eqref{largeh}. At the origin,
\(W_s(0,0)=-s^p/p\), whose supremum is zero. This completes the proof of \eqref{sup}.

Finally, \(W_s(A)\le\av{W_s(A+D\varphi)}\le\av{G(A+D\varphi)}\).
Taking the supremum on the left proves quasiconvexity of \(G\).
Thus \eqref{EE} holds and \(B\le E\).

\SH{Two successive perturbations}
\section{Returning to the operator}\label{lower}

We now prove \(B\ge E\).

Consider a perturbation of the constant pair \((a,b)\)
by \((f,Sf)\), where \(f\in\A\) depends only on
\(m\cdot\xi\) for some nonzero \(m\in\Z^2\).
All nonzero frequencies of \(f\) are then integer
multiples of \(m\). Since positive and negative
multiples have the same multiplier, \(Sf=\lambda f\),
where \(\lambda=\bar m/m\).

\begin{lemma}\label{zig}
For every \(a,b,c\in\C\) and every \(\lambda\in\C\)
with \(|\lambda|=1\), the function
\[
 t\longmapsto B(a+tc,b+t\lambda c)
\]
is concave on \(\R\).
\end{lemma}

\begin{proof}
First take \(\lambda=\bar m/m\) for some nonzero
\(m\in\Z^2\). Let \(Z_0,Z_1\in\C^2\) satisfy
\[
 Z_1-Z_0=(c,\lambda c)
\]
and put
\[
 Z=(1-\theta)Z_0+\theta Z_1,
 \qquad 0<\theta<1.
\]
Our aim is to prove that
\[
 B(Z)\ge (1-\theta)B(Z_0)+\theta B(Z_1).
\]

\lead{The first perturbation}
On the circle choose an interval \(I\) of normalized
length \(\theta\).

We wish to construct a first perturbation which takes
\(Z\) to \(Z_1\) on a set of normalized measure \(\theta\)
and to \(Z_0\) elsewhere. Observe that
\[
 Z_1-Z=(1-\theta)(c,\lambda c),\qquad
 Z_0-Z=-\theta(c,\lambda c).
\]
Since the Beurling--Ahlfors transform acts as multiplication
by \(\lambda\) on mean-zero functions of \(m\cdot\xi\),
it suffices to arrange the desired increments in the
first coordinate.

Consider therefore the function
\[
 g(\xi)=c\big(\ind_I(m\cdot\xi)-\theta\big).
\]
Since \(m\ne0\), the variable \(m\cdot\xi\) is uniformly
distributed on the circle, so \(g\) has mean zero.
Moreover, \(Sg=\lambda g\), and hence
\[
 Z+(g(\xi),Sg(\xi))=
 \begin{cases}
 Z_1,&m\cdot\xi\in I,\\
 Z_0,&m\cdot\xi\notin I.
 \end{cases}
\]
To obtain an admissible trigonometric polynomial we shall
approximate the indicator by its Fej\'er means.

\lead{Allow a different second function in each case}
Having reached \(Z_0\) or \(Z_1\), we would like to
continue with a second perturbation which may depend
on which of the two points we have reached.

Choose \(u_0,u_1\in\A\) independently.
Let \(q_j(\xi)\) be the \(j\)-th Fej\'er mean of
\(\ind_I\) evaluated at \(m\cdot\xi\).
Thus \(0\le q_j\le1\) and \(\av{q_j}=\theta\).

Let \(\eta\) be the variable on a second copy of the
torus. Put
\[
\begin{aligned}
 g_j(\xi)&=c(q_j(\xi)-\theta),\\
 V_j(\xi,\eta)&=(1-q_j(\xi))u_0(\eta)
                  +q_j(\xi)u_1(\eta).
\end{aligned}
\]
We have \(Sg_j=\lambda g_j\).

The role of \(V_j\) is to select, in the limit,
the function \(u_0\) or \(u_1\) according to the
outcome of the first perturbation.

We must now realize these two successive perturbations
using a single admissible polynomial in \eqref{Bdef}.

\lead{Separate the frequencies}
With \(j\) fixed, consider
\[
 f_M(\xi)=g_j(\xi)+V_j(\xi,M\xi).
\]
This use of frequency separation goes back to
Bourgain \cite{Bou}.

Each frequency \((\ell,n)\) of \(V_j\) has \(n\ne0\),
since both \(u_0\) and \(u_1\) have mean zero.
Thus \(\ell+Mn\ne0\) for all sufficiently large
integers \(M\), so that \(f_M\in\A\).

Moreover, since
\[
 \frac{\overline{\ell+Mn}}{\ell+Mn}
 \longrightarrow \frac{\bar n}{n},
\]
and only finitely many frequencies are involved,
we have uniformly in \(\xi\)
\[
 Sf_M(\xi)=\lambda g_j(\xi)
       +(S_\eta V_j)(\xi,M\xi)+o(1).
\]
Here \(S_\eta\) acts only in the second variable.

For every continuous function \(H\) on
\(\T^2\times\T^2\),
\[
 \av{H(\xi,M\xi)}_\xi
 \longrightarrow
 \av{H(\xi,\eta)}_{\xi,\eta}.
\]
This follows first for characters and then by
uniform approximation.

\lead{Pass to the limits}
By the definition of \(B\),
\[
 B(Z)\ge\av{P\big(Z+(f_M,Sf_M)\big)}_\xi.
\]
Letting \(M\to\infty\) with \(j\) fixed therefore gives
\[
 B(Z)\ge
 \av{P\big(Z+(g_j,\lambda g_j)
             +(V_j,S_\eta V_j)\big)}_{\xi,\eta}.
\]

Now let \(j\to\infty\).
Since \(q_j\) converges almost everywhere to
\(\ind_I(m\cdot\xi)\), bounded convergence gives
\[
\begin{aligned}
 B(Z)\ge{}&
 (1-\theta)\av{P\big(Z_0+(u_0,Su_0)\big)}_\eta\\
 &+\theta\av{P\big(Z_1+(u_1,Su_1)\big)}_\eta.
\end{aligned}
\]
Recall that \(u_0\) and \(u_1\) were chosen
independently. Taking the two suprema independently
therefore yields
\[
 B(Z)\ge(1-\theta)B(Z_0)+\theta B(Z_1),
\]
as desired.

\lead{Arbitrary directions}
It remains to remove the restriction that
\(\lambda=\bar m/m\) for some nonzero \(m\in\Z^2\).

Since the directions of integer vectors are dense
in the unit circle, so are the numbers \(\bar m/m\).
Choose a sequence \(\lambda_n\) of such numbers
converging to \(\lambda\).

Keeping the centre \(Z\) fixed, put
\[
\begin{aligned}
 Z_{0,n}&=Z-\theta(c,\lambda_n c),\\
 Z_{1,n}&=Z+(1-\theta)(c,\lambda_n c).
\end{aligned}
\]
By what we have just proved,
\[
 B(Z)\ge(1-\theta)B(Z_{0,n})+\theta B(Z_{1,n}).
\]

As a supremum of continuous functions, \(B\) is
lower semicontinuous. Since \(Z_{0,n}\to Z_0\)
and \(Z_{1,n}\to Z_1\), taking the lower limit
gives
\[
 B(Z)\ge(1-\theta)B(Z_0)+\theta B(Z_1).
\]
This proves the asserted concavity for every
\(\lambda\) of modulus one.
\end{proof}

\SH{What one-dimensional tests force}
\section{Why the other formula is forced}\label{force}
A matrix increment \((c,d)\) has determinant \(|d|^2-|c|^2\).
Consequently Lemma~\ref{zig} says exactly that \(B\) is
\emph{rank-one concave}, that is, concave along lines on which
the nonzero increments have rank one. The least such majorant of
\(P\) is \(E\) by \cite[Theorem~4.2]{AIPS}, using the martingale
calculation of Vasyunin and Volberg \cite{VV}. This already gives
\(B\ge E\).

We include a direct argument to see how this lower bound arises.
The upper bound gives \(P\le B\le E\), hence \(B=P\) for \(y\le kx\).
We need to understand the other side of the dividing line.

\subsection{Fixing the phases}
Use the order of the coordinates in \sect{scale}. Fix complex units
\(u,w\) and let \(b_0(X,Y)\) be \(B(Xu,Yw)\) if \(p>2\), and
\(B(Yw,Xu)\) if \(p<2\), for real \(X,Y\). Scaling \(f\) in
\eqref{Bdef} gives homogeneity of degree \(p\). The function \(b_0\)
is even in each variable. Indeed a quarter turn on
the torus changes the sign of the multiplier, so \(B(a,-b)=B(a,b)\).
Replacing \(f\) by \(-f\) changes both signs simultaneously.

By Lemma~\ref{zig} the finite function
\[
       g(t)=b_0(t,1-t),\qquad t\in\R,
\]
is concave. The dividing line meets the segment \(0\le t\le1\) at \(t_0=1/p\),
where \(g(t_0)=0\). By evenness and homogeneity, for \(\delta>0\),
\[
 g(-\delta)=b_0(\delta,1+\delta)
          =(1+2\delta)^p g\left(\frac{\delta}{1+2\delta}\right).
\]
Taking the left derivative at zero gives
\(g'_-(0)=-2p\,g(0)-g'_+(0)\).
Since \(g'_-(0)\ge g'_+(0)\), it follows that \(g'_+(0)\le-pg(0)\).

\subsection{The tangent and the chord}
Concavity now gives
\[
  0=g(1/p)\le g(0)+\tfrac1p g'_+(0)\le0 .
\]
Thus the supporting line at zero also passes through \((1/p,0)\).
The chord and the supporting line agree, so \(g\) is affine on
\([0,1/p]\). Let \(P_0,U_0\) denote \(P,U\) along the same line.
Since \(g\ge P_0\) with equality at \(t_0\),
\[
 g'_-(t_0)\le P_0'(t_0)\le g'_+(t_0).
\]
Concavity forces equality throughout. Also \(U_0\) is affine on
\([0,1]\) since the moduli sum to one, and \(U_0'(t_0)=P_0'(t_0)\)
since \(U_0\ge P_0\) with equality there. Thus \(g=U_0\) on
\([0,1/p]\). Taking \(t=x/(x+y)\) and using homogeneity and the
arbitrary phases gives \(B=U\) on \(y\ge kx\), proving
Theorem~\ref{main}. \hfill\(\square\)

\SH{The two envelopes}
\section{Consequences}\label{end}
\subsection{The two envelopes}
Write \(P^{\rd}\) and \(P^{\qc}\) for the least rank-one concave
and quasiconcave majorants of \(P\), respectively.
Every continuous quasiconcave majorant bounds the averages
in \eqref{Bdef} from above. Conversely, we have proved that
\(B=E\) is itself such a majorant. Thus, using
\cite[Theorem~4.2]{AIPS},
\[
                       P^{\rd}=B=P^{\qc}.
\]
In operator language, allowing all the perturbations in \eqref{Bdef}
gives precisely the value forced by the one-dimensional tests
and their successive application.

\subsection{A remainder when \texorpdfstring{\(p=4\)}{p = 4}}
Fix \(a\in\C\) and \(f\in\A\). For \(H(b)=\av{|b+Sf|^4}-|b|^4\),
Plancherel and the zero mean of \(Sf\) give
\[
  \Delta_b H=16\big(\av{|b+Sf|^2}-|b|^2\big)=16\av{|f|^2}.
\]
Hence \(H(b)-4|b|^2\av{|f|^2}\) is harmonic. On \(|b|=3|a|\)
Theorem~\ref{main} gives \(H(b)\le81(\av{|a+f|^4}-|a|^4)\).
The maximum principle therefore gives, throughout \(|b|\le3|a|\),
\[
 \av{P(a+f,b+Sf)}+
      4\big(9|a|^2-|b|^2\big)\av{|f|^2}\le P(a,b).
\]
In particular, in the open region \(|b|<3|a|\) the zero function
is the unique maximizer.

\lead{AI disclosure}
ChatGPT was used in developing the cutoff argument, checking
calculations and drafting this manuscript.

\begingroup\linespread{1.00}\footnotesize
\renewcommand{\refname}{References}

\endgroup

\begin{thebibliography}{AIPS}
\setlength{\itemsep}{2pt}
\setlength{\parskip}{0pt}

\bibitem[Ag]{Ag}
A.~Agazzi, K.~Astala, R.~Ba\~nuelos, G.~Bruno, G.~Cassese, D.~Faraco,
A.~Guerra, M.~Hormozi, B.~Kirchheim, A.~Koski, V.~Kova\v c,
J.~Kristensen, F.~Pasqualotto, I.~Prause, E.~Saksman, V.~\v Sver\'ak,
L.~Sz\'ekelyhidi, R.~Tione, A.~Volberg and H.~Yang,
\emph{Sharp higher integrability theory, Part I: The \(L^p\)-norm of the
Beurling--Ahlfors transform}, \href{https://arxiv.org/abs/2609.28311v2}{arXiv:2609.28311v2} (2026).

\bibitem[AIPS]{AIPS}
K.~Astala, T.~Iwaniec, I.~Prause and E.~Saksman,
\emph{A hunt for sharp
\(L^p\)-estimates and rank-one convex variational integrals},
Filomat \textbf{29} (2015), 245--261.

\bibitem[Ba]{Ba}
R.~Ba\~nuelos,
\emph{Lectures in Analysis},
lecture notes, Purdue University, July 2020.

\bibitem[BM]{BM}
A.~Baernstein II and S.~J.~Montgomery-Smith,
\emph{Some conjectures about
integral means of \(\partial f\) and \(\bar\partial f\)},
in \emph{Complex Analysis and Differential Equations} (Uppsala, 1997),
Uppsala Univ., 1999, 92--109.

\bibitem[Bou]{Bou}
J.~Bourgain, 
\emph{Some remarks on Banach spaces in which martingale
difference sequences are unconditional}, Ark. Mat. \textbf{21} (1983), 163--168.

\bibitem[Bu]{Bu}
D.~L.~Burkholder, 
\emph{Sharp inequalities for martingales and
stochastic integrals}, Ast\'erisque \textbf{157--158} (1988), 75--94.

\bibitem[VV]{VV}
V.~Vasyunin and A.~Volberg,
\emph{Burkholder's function via Monge--Amp\`ere equation}, Illinois J. Math. \textbf{54} (2010), 1393--1428.
\end{thebibliography}
\end{document}